\documentclass[12pt, reqno]{amsart}

\usepackage{amssymb,amsmath,amsthm,graphicx,enumitem,systeme, array,enumitem,commath,mathtools,multicol,url,tikz,upgreek}
\usepackage{setspace,blindtext}
\usepackage{varioref}
\usepackage[colorlinks=true,linkcolor=blue]{hyperref}
\usepackage[capitalise]{cleveref}
\usepackage{blindtext}
\usepackage{fancyhdr}
\usepackage{pgfplots}
\usepackage{geometry}
\usepackage{mathabx}

\usepackage{CJKutf8}
\newcommand{\zh}[1]{\begin{CJK*}{UTF8}{bsmi}#1\end{CJK*}}

\usepackage{xcolor}
\usepackage{caption}
\allowdisplaybreaks % Breaks as freely as possible

\theoremstyle{plain}

\theoremstyle{definition}

\title[Were We Ever Meant to Do Mathematics?]{Were We Ever Meant to Do Mathematics?\\ An evolutionary perspective}

\author{Chanatip Sujsuntinukul}
\address{Department of Mathematics, The University of Hong Kong, Run Run Shaw Building, Pokfulam, Hong Kong}
\email{chanatip@connect.hku.hk}

\begin{document}

\maketitle

\section{An existential crisis and a coping mechanism}\label{sec1}

\noindent
We all know that mathematics has played an important role
in human civilisation for thousands of years, from counting
the number of cows in a barn to sending rockets into space.
When we think of the people behind all this, we tend to
picture a bunch of nerds speaking some alien language and
spending their entire day scribbling on blackboards.
As the Hungarian mathematician Alfréd Rényi famously
remarked~\cite{Renyi}, \\

\begin{quote}
    \textit{``A mathematician is a machine for turning
coffee into theorems.''}
\end{quote}

\hfill

\noindent
Rényi presumably had an \textit{organic} machine in mind.
But what if there were an \textit{inorganic} machine
that could also produce theorems (and did not even
run on caffeine)?\\

\noindent
2026 was a crazy year for me, and probably for many of us.
Many mathematicians have found themselves facing something
of an existential crisis with the advent of ``very smart''
large language models. In just a few months,
we have seen announcements of AI-assisted solutions to
extraordinarily difficult mathematical problems that have
resisted human efforts for decades, if not centuries.\\

\noindent
In September 2026, OpenAI
announced a negative solution to the Navier--Stokes
existence and smoothness problem, one of the seven
Millennium Prize Problems~\cite{OpenAI-NS}.
In October, it released 722 manuscripts claiming
solutions to numerous well-known open
problems~\cite{OpenAI-Math,Xie2026}.
In November, Levent Alpöge, a mathematician at
Anthropic, announced an AI-assisted proof of the
Riemann hypothesis, yet another Millennium Prize
Problem~\cite{Alpoge-RH}.
Then, in December, he announced that he and a colleague
had obtained a proof of the $abc$ conjecture~\cite{Alpoge-ABC}.
And as if that were not enough, later that very month,
Sam Altman, the CEO of OpenAI, rather casually shared
on X a claimed proof of the Birch and Swinnerton-Dyer
rank conjecture for elliptic curves over $\mathbb{Q}$~\cite{Altman-BSD,OpenAI-BSD},
a \textit{third} Millennium Prize
Problem. For comparison, prior to 2026,
only one of the seven Millennium Prize Problems had
been solved, namely the Poincaré conjecture, by
Grigori Perelman~\cite{Clay-Millennium}. Apparently, electricity will do just as well as caffeine.\\

\noindent
When OpenAI launched ChatGPT in November 2022~\cite{OpenAI-ChatGPT},
I certainly did not see any of this coming. If someone had told me
three years ago that I would read an announcement of an AI-assisted
proof of the Riemann hypothesis in my lifetime, let alone in 2026,
I would never have believed it! For years, we have comforted ourselves with the thought that AI could never undertake genuinely creative work. I, too, held this belief until the middle of 2026. By now, however, I think I was spectacularly wrong.\\

\noindent
I had spent a good deal of time wondering how \textit{artificial}
intelligence could possibly do mathematics. It had hardly occurred
to me to ask how our \textit{natural} intelligence managed it.
What if our “little human brains” are not really meant to handle complicated quantitative tasks? What if we are, after all, a little more like other animals than we would care to admit? I must confess that I find this thought strangely comforting. Perhaps, in the face of all these recent developments, it is time for me to embrace a little Daoist humility.\footnote{In the \textit{Zhuangzi}, Chapter 17,
``Autumn Floods'' (\zh{秋水}), we read:
\zh{井蛙不可以語於海者，拘於虛也。}
This can be translated as
\textit{``You cannot discuss the ocean with a frog
living in a well, for it is confined by its surroundings.''}
Perhaps we mathematicians have been the frogs all along!}
I first came across this idea in a 2021 interview with Richard
Borcherds, a 1998 Fields medallist~\cite{Borcherds2021}.
He made the amusing observation that, from an evolutionary
perspective, perhaps humans were never meant to do maths. Below is an excerpt from that clip.\\

\begin{quote}
   \textit{ “I'm not puzzled by most people's inability to understand math. What really puzzles me is the fact that anyone can understand math at all. If you are an evolutionary psychologist, you can pretty much prove that no human could possibly do mathematics. Because, think about where we evolved. We were running around on probably the African plains being chased by leopards or something. And if you get someone who stops to wonder about large cardinals, well, 10 minutes later, they are going to be passing through the digestive system of some large carnivore. The mathematics gene should have been wiped out by high evolutionary pressure. So, why do humans get interested in mathematics? This is what's difficult to explain.”}
\end{quote}

\begin{figure}[htbp]
    \centering
    \includegraphics[width=0.5\textwidth]{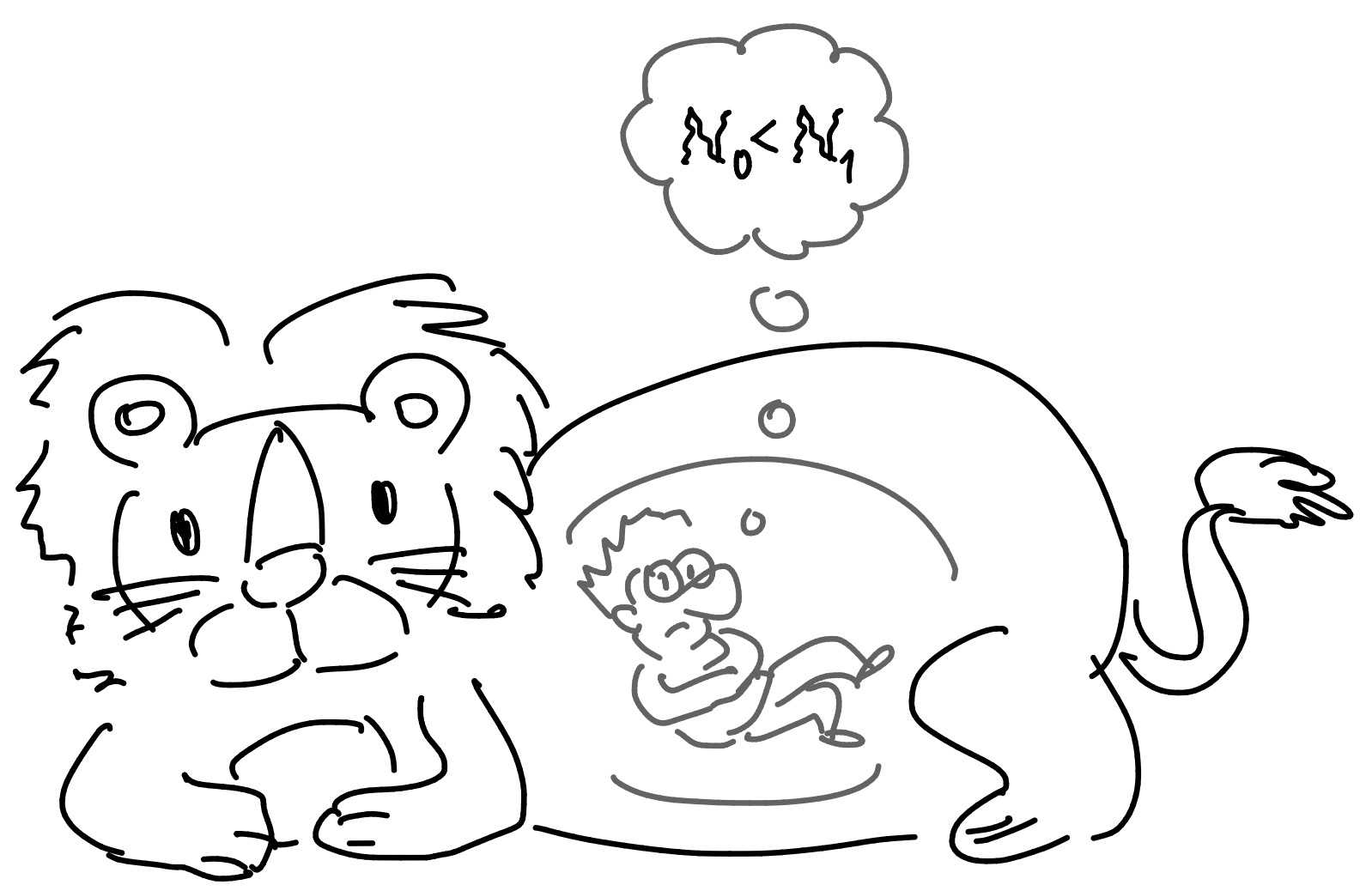}
    \caption{The unfortunate fate of an early set theorist (drawn by me)}
    \label{fig:evolution}
\end{figure}

\noindent
As it turns out, Borcherds was not the first person to wonder about this!
I would like to explore three questions.
\begin{enumerate}
    \item  How did we learn to count?
    \item  How can we understand abstract mathematics?
    \item  Why do some humans actually enjoy doing maths?
\end{enumerate}

\section{How did we learn to count?}\label{sec2}

%\noindentI think there is a slightly more provocative question to ask:\textit{Did humans evolve the ability to count, or did humans invent counting?}\\

\noindent
Let me first point out that numerical abilities are by no
means exclusive to humans. In fact, there is experimental
evidence suggesting that even the lion responsible for the
unfortunate demise of our mathematician in Figure~\ref{fig:evolution} possesses
some rudimentary numerical ability.\\

\noindent
Consider the following experiment conducted by McComb,
Packer, and Pusey in 1994~\cite{McComb1994}.
Suppose two animals are competing over a territory.
Before engaging in a fight, each animal might wish to
assess whether its opponent is physically stronger.
When animals compete in groups, however, an additional
consideration comes into play: \textit{How many of us are
there, and how many of them are there?}
An incorrect assessment could result in serious injury,
death, or the loss of territory.\\

\noindent
The researchers conducted a series of playback experiments
involving 21 lion prides in Serengeti National Park, Tanzania.
They simulated territorial intrusions by playing recordings
of (i) a single unfamiliar lioness roaring and (ii) three
unfamiliar lionesses roaring in chorus. They then observed
how the defending lionesses responded. Three particularly
interesting observations emerged.
\begin{itemize}
    \item The lionesses were less likely to approach three
    intruders than a single intruder.
    \item On occasions when they did approach three
    intruders, they generally proceeded more cautiously.
    \item They adjusted their responses according to the
    size and composition of their own group, sometimes
    roaring to recruit absent companions.
\end{itemize}

\noindent
Perhaps even more interestingly, as Nieder~\cite{Nieder2020}
points out, the best predictor of the probability of
approaching the intruders was the ratio
\[
    \frac{\text{Number of adult defenders}}
         {\text{Number of intruders}}.
\]
Of course, I am by no means suggesting that lionesses
perform long division before engaging in a territorial
dispute. Nevertheless, this experiment provides compelling
evidence of quantitative assessment in a natural setting
with obvious implications for survival.\\

\noindent
In his 2020 review, Nieder~\cite{Nieder2020} discusses
a variety of other circumstances in which possessing
some degree of numerical competence may confer an
evolutionary advantage. A predator may benefit from
assessing the size of a group of prey, whereas a potential
victim may improve its chances of survival by joining a
larger group for protection. Even in matters of reproduction,
animals may benefit from assessing the number of potential
competitors. These are but a few examples of how quantitative
cognition manifests itself across the animal kingdom.
An interesting question, however, is how animals
(including ourselves) internally represent quantities.\\

\noindent
Suppose I briefly show you two collections of dots, one
containing 100 dots and the other containing 200.
You would probably have little difficulty identifying
the larger collection without explicitly counting the dots.
Now suppose that, instead, the two collections contain
100 and 101 dots, respectively. Suddenly, the very same
task becomes extraordinarily difficult.
This phenomenon is associated with what cognitive
scientists call the \textit{approximate number system}
(ANS), a cognitive mechanism that allows organisms to
estimate and compare quantities without explicitly
counting them. Interestingly, the precision of this
system exhibits a rather elegant mathematical regularity,
known as \textit{Weber's law}~\cite{Nieder2020}.\\

\noindent
More precisely, suppose we wish to distinguish between
two quantities $n$ and $n+\Delta n$. Weber's law suggests
that, for a fixed level of discrimination accuracy, the
minimum detectable difference $\Delta n$ approximately
satisfies
\[
    \frac{\Delta n}{n}\approx k,
\]
where $k>0$ is a constant known as the \textit{Weber
fraction}. Consequently, the difficulty of distinguishing
between two quantities depends approximately on their
ratio. For instance, distinguishing between $10$ and $20$
objects should be roughly as easy as distinguishing
between $1000$ and $2000$ objects. On the other hand,
distinguishing between $100$ and $110$ objects is considerably
more difficult, let alone distinguishing between $1000$
and $1001$.\\

\noindent
Yet I suspect that none of the readers of this article
would have the slightest difficulty distinguishing the
written numerals $1000$ and $1001$. Indeed, one number is
even and the other is odd! The quantities are just as close
as before. What has changed is how we represent them.\\

\noindent
Consider, for instance, the seemingly innocuous number $7$.
There is already quite a lot that we can say about it.
It is precisely $1+1+1+1+1+1+1$. It comes immediately
after $6$ and immediately before $8$. Adding $3$ to it
gives $10$, and it happens to be both odd and prime.
Moreover, we can represent it in a variety of ways,
such as VII in Roman numerals or $111_2$ in binary.
Perhaps more fundamentally, we recognise that seven
apples, seven lions, and seven differential equations
all share something in common, despite having very
little else to do with one another.\\

\noindent
In his rather provocatively titled paper
\textit{Is There Really an Evolved Capacity for Number?},
Núñez~\cite{Nunez2017} argues that an important distinction
ought to be made between what he calls \textit{quantical}
and \textit{numerical} cognition. The former refers to
our biologically endowed ability to process quantities,
such as recognising small collections of objects or
approximately comparing larger ones. The latter involves
the representation and manipulation of exact, abstract
numbers through symbolic systems. According to Núñez,
although evolution may have equipped us with the
cognitive prerequisites for the development of arithmetic,
the emergence of arithmetic itself owes much to human
culture, language, and symbolic representation.
Being able to tell that one collection of apples is
larger than another is, after all, quite a different
matter from knowing that $7$ is a prime number.\\

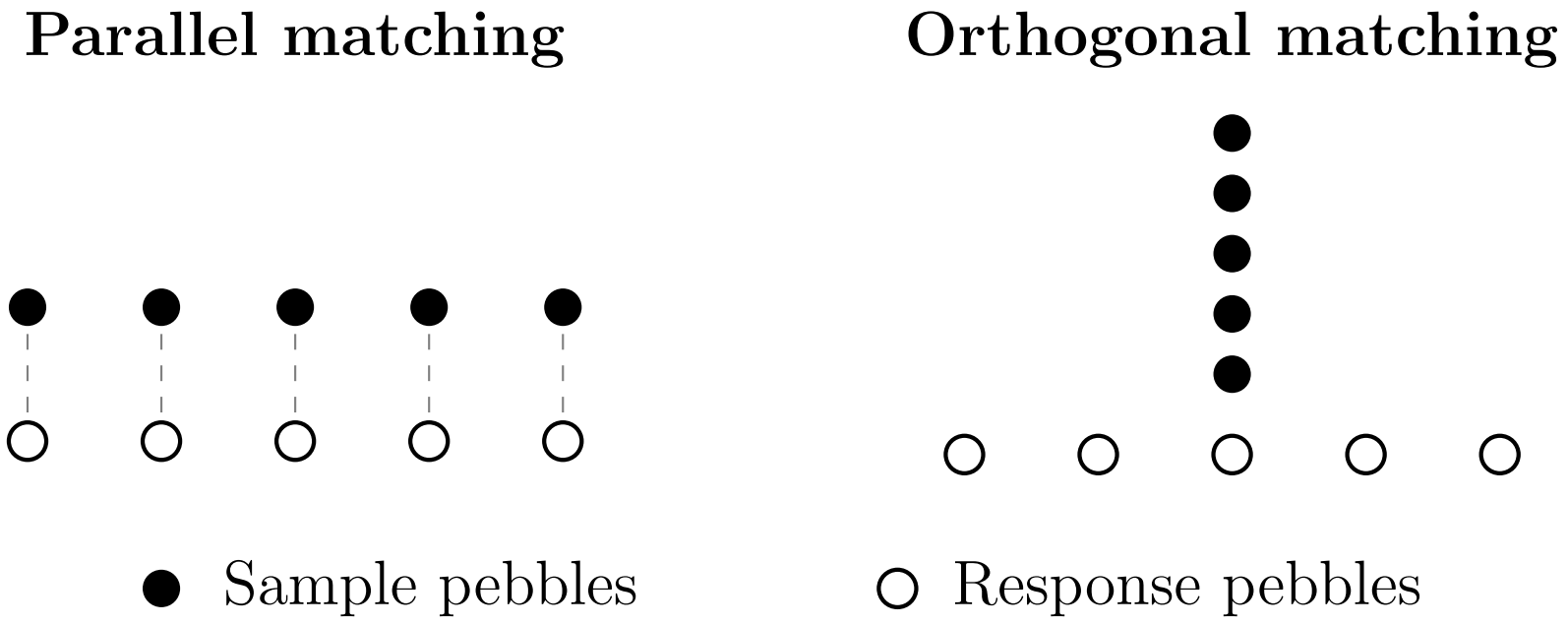
\begin{figure}[htbp]
\centering
\begin{tikzpicture}[scale=0.9]

% Parallel matching
\begin{scope}
    \node at (0,2.5) {\textbf{Parallel matching}};

    \foreach \x in {-2,-1,...,2}{
        \fill (\x,0.5) circle (0.14);
        \draw[thick] (\x,-0.5) circle (0.14);
        \draw[dashed,gray] (\x,0.3)--(\x,-0.3);
    }
\end{scope}

% Orthogonal matching
\begin{scope}[xshift=7cm]
    \node at (0,2.5) {\textbf{Orthogonal matching}};

    \foreach \y in {0,0.45,...,1.8}{
        \fill (0,\y) circle (0.14);
    }

    \foreach \x in {-2,-1,...,2}{
        \draw[thick] (\x,-0.6) circle (0.14);
    }
\end{scope}

% Legend
\fill (-1,-1.6) circle (0.14);
\node[right] at (-0.7,-1.6) {Sample pebbles};

\draw[thick] (4.5,-1.6) circle (0.14);
\node[right] at (4.75,-1.6) {Response pebbles};

\end{tikzpicture}
\caption{Schematic illustration of the two matching
tasks described by Pitt et al.~\cite{Pitt2022}.
Filled circles represent the pebbles presented by
the experimenter, while empty circles represent
those arranged by the participant.}
\label{fig:matching}
\end{figure}

\noindent
Now, an even more intriguing question is whether number
words are merely convenient labels for numerical concepts
that we already possess, or whether they play a fundamental
role in our ability to represent those concepts.
In 2022, Pitt et al.~\cite{Pitt2022} studied 30 adults
from the Tsimane', an Indigenous population in Bolivia,
whose familiarity with verbal counting varied considerably.
The participants were divided into two groups.
\begin{enumerate}
    \item 15 participants who encountered difficulties
    counting before reaching $20$.
    \item 15 participants who could count beyond $40$.
\end{enumerate}
This variation enabled the researchers to investigate
the relationship between an individual's knowledge of
number words and their ability to represent exact
quantities. The participants were asked to complete two
matching tasks, illustrated in Figure~\ref{fig:matching}.\\

\noindent
\textbf{Task A. Parallel matching.}
The experimenter arranged a collection of pebbles
in a horizontal line. Participants were then asked
to construct a second, parallel line containing exactly
the same number of pebbles. Notice that this task
can be completed without knowing how to count.
Indeed, one simply places a pebble opposite each
pebble in the original collection. All participants
successfully completed the initial parallel-matching
trials, even when presented with as many as 15 pebbles.\\

\noindent
\textbf{Task B. Orthogonal matching.}
The experimenter then arranged the sample pebbles
in a line perpendicular to the participant's response
line, thereby preventing the immediate spatial alignment
of corresponding pebbles. Both collections remained
visible throughout the task, so participants were
required neither to memorise the original collection
nor to perform any arithmetic. All they had to do
was reproduce its cardinality.

\noindent
The researchers developed a statistical model to
estimate the point at which each participant switched
from exact to approximate numerical matching.
Remarkably, these transition points were generally
bounded above by the participants' respective verbal
counting ranges. Among the 15 participants with more
limited counting vocabularies, only one had an estimated
transition point exceeding the highest number they
could verbally count to. Beyond their respective
counting ranges, their responses were, on average,
seven times as likely under the approximate model
as under the exact model.
These findings led the authors to argue that number
words play a functional role in our ability to represent
large exact quantities. This, of course, does not rule
out the possibility that other symbolic systems or
external aids might serve a similar purpose.\\

\noindent
There is something rather amusing about this experiment
from a mathematician's perspective. In the first task,
the participants could establish that two collections
contained equally many objects without necessarily
knowing how many objects either collection contained.
This is, of course, precisely the principle of one-to-one
correspondence familiar to every student of elementary
set theory. Recall that
\[
    |A|=|B|
    \quad\Longleftrightarrow\quad
    \text{there exists a bijection } f:A\to B.
\]
This is easy enough to understand for finite sets. But
when confronted with infinite sets, even professional
mathematicians must abandon the ordinary procedure of
counting their elements one by one and resort to
essentially the same idea.\\% For example, the set of even integers $2\mathbb{Z}$ unintuitively has the same size as the set of integers $\mathbb{Z}$ by looking at the bijection $n\mapsto 2n$.\\

\noindent
It appears, therefore, that evolution may have equipped
us with a sense of quantity, while much of what we
ordinarily understand by counting is a product of
human culture. But even if we were to grant ourselves
a satisfactory explanation of how humans came to
understand the natural numbers, we would still be
left with the rather uncomfortable task of explaining
how we came to understand the transfinite ones.

\section{Understanding abstract mathematics beyond survival}
\label{sec3}

\noindent
By now, I hope to have convinced the reader that possessing
some elementary mathematical ability might increase one's
chances of survival. What remains considerably less clear
to me, however, is how we came to make sense of abstract
mathematical concepts such as infinity.\\

\noindent
It turns out that Borcherds was by no means the first
person to be puzzled by this question. In fact, Alfred
Russel Wallace, who independently formulated the theory
of evolution by natural selection alongside Charles Darwin,
devoted an entire subsection of his 1889 book
\textit{Darwinism} to this very question.
Under the heading \textit{The Origin of the Mathematical
Faculty}, he wrote~\cite[p.~466]{Wallace1889}:\\

\begin{quote}
    \textit{``We have to ask, therefore, what relation
    the successive stages of improvement of the mathematical
    faculty had to the life or death of its possessors
    \ldots''}
\end{quote}

\hfill

\noindent
Interestingly, Wallace explicitly distinguished elementary
counting, whose usefulness we have already discussed, from
advanced mathematical reasoning. He was willing to grant that the
transition between the two was gradual. What puzzled him was what
drove it. His argument can be
summarised as follows.
\begin{itemize}
    \item  Natural selection favours heritable
traits that confer advantages in survival and reproduction.
\item Our distant ancestors, however, presumably had very little
use for advanced mathematics, philosophy, or theoretical
science. 
\item How, then, could natural selection have equipped
us with intellectual abilities so remarkably far beyond
our ancestral needs? 
\end{itemize}
Wallace found this sufficiently
puzzling that he eventually concluded that some additional
agency beyond natural selection must have been responsible
for the development of these faculties.\\

\noindent
There is, however, a subtle difficulty with this line
of reasoning. The fact that an organism is capable of
performing a particular activity does not necessarily
imply that natural selection specifically favoured
its ability to perform that activity. Consider, for
instance, a bird using its beak to open a commercially
manufactured bottle. It would be rather absurd to
conclude that some evolutionary pressure involving
bottled beverages must have acted on its ancestors.
Similarly, one might argue that our ability to understand
the Riemann hypothesis arose from cognitive mechanisms
that originally served entirely different purposes.\\

\noindent
Indeed, nearly two decades before the publication of
Wallace's \textit{Darwinism}, Charles Darwin had emphasised
the continuity between human and animal minds in his 1871 book
\textit{The Descent of Man}~\cite[Vol.~I, p.~105]{Darwin1871}:\\

\begin{quote}
    \textit{``Nevertheless the difference in mind between
    man and the higher animals, great as it is, is certainly
    one of degree and not of kind.''}
\end{quote}

\hfill

\noindent
Darwin thus regarded many of our intellectual faculties
as developments of capacities already present in other
animals. Such a view does not require us to believe that
advanced mathematics itself was ever essential to the
survival of our ancestors. It does, however, leave us
with the rather formidable task of explaining how these
elementary cognitive capacities could eventually give
rise to something as sophisticated as modern mathematics.\\

\noindent
How, then, did we become capable of abstraction?
In 2010, Steven Pinker~\cite{Pinker2010} proposed two
complementary hypotheses that might help resolve
Wallace's paradox.\\

\noindent
\textbf{The cognitive niche.}
Rather than evolving particularly impressive physical
weapons, humans became increasingly dependent on their
ability to understand and manipulate their environment.
A lion possesses claws, whereas a human can construct
a spear. A bird possesses wings, whereas a human can
(eventually) construct an aeroplane.
Pinker argues that three mutually reinforcing abilities
were particularly important in the course of human
evolution.
\begin{itemize}
    \item The ability to reason about cause and effect.
    \item The ability to cooperate with other individuals.
    \item The ability to communicate through language.
\end{itemize}
Together, these abilities enabled humans to accumulate
knowledge across generations and solve increasingly
complicated problems. This may explain how we came
to construct spears, but how exactly did we get from
spears to spectral theory?\\

\noindent
\textbf{Metaphorical abstraction.}
The central idea is that humans can apply cognitive
structures originally developed for reasoning about
concrete objects and situations to abstract entities
sharing similar logical relationships.
Consider, for instance, the following three sentences.
\begin{itemize}
    \item The lion is \textit{approaching} the mathematician.
    \item The sequence is \textit{approaching} its limit.
    \item The probability is \textit{approaching} zero.
\end{itemize}
The first describes a physical movement (and a rather
unfortunate one at that), whereas the latter two concern
abstract mathematical objects. Yet, in all three cases,
we seem to appeal to essentially the same spatial intuition.
Pinker suggests that our ability to transfer and combine
such cognitive structures helps explain our capacity for
scientific and mathematical reasoning.\\

\noindent
Let me illustrate this idea with a particularly familiar
example from mathematics. Suppose, once again, that our
unfortunate mathematician wishes to escape from the lion.
Clearly, possessing some intuitive understanding of
physical distance would be advantageous. Let $x$ and $y$
denote the positions of the lion and the mathematician,
respectively. What can we say about the distance
$d(x,y)$ between them?

\begin{figure}[htbp]
\centering
\begin{tikzpicture}[scale=0.95]
    \coordinate (X) at (0,0);
    \coordinate (Y) at (7,0);
    \coordinate (Z) at (2.7,2.5);

    \draw[thick] (X) -- (Y)
        node[midway,below=5pt] {$d(x,y)$};

    \draw[thick,dashed] (X) -- (Z)
        node[midway,above left] {$d(x,z)$};

    \draw[thick,dashed] (Z) -- (Y)
        node[midway,above right] {$d(z,y)$};

    \fill (X) circle (2pt)
        node[below left] {$x$ (lion)};
    \fill (Y) circle (2pt)
        node[below right] {$y$ (mathematician)};
    \fill (Z) circle (2pt)
        node[above=3pt] {$z$ (bush)};
\end{tikzpicture}
\caption{The triangle inequality}
\label{fig:triangle}
\end{figure}
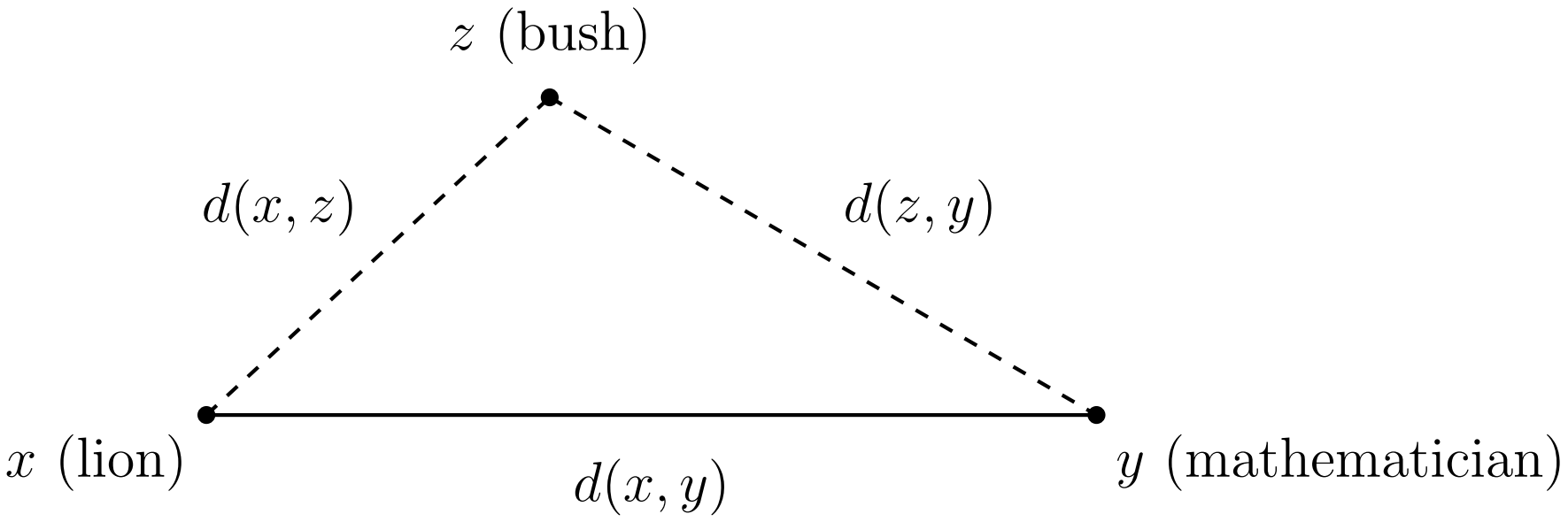

\begin{itemize}
    \item \textit{Non-negativity and identity of
    indiscernibles.} The distance between the lion and
    the mathematician cannot be negative, and it vanishes
    precisely when they occupy the same position
    (a situation our mathematician would presumably
    prefer to avoid). That is,
    \[
        d(x,y)\geq 0,\quad\text{and}\quad
        d(x,y)=0\iff x=y.
    \]

    \item \textit{Symmetry.} The distance from the lion
    to the mathematician is the same as that from the
    mathematician to the lion, regardless of which of
    the two is doing the chasing. Thus, we have
    \[
        d(x,y)=d(y,x).
    \]

    \item \textit{Triangle inequality.} Suppose there
    is a third object in the vicinity, say a bush at
    position $z$. The straight-line distance between
    the lion and the mathematician cannot exceed the
    distance travelled by taking a detour via the bush (Figure~\ref{fig:triangle}).
    In other words,
    \[
        d(x,y)\leq d(x,z)+d(z,y).
    \]
\end{itemize}

\noindent
The mathematically inclined reader will immediately
recognise these as the defining properties of a metric.
Let us now take a few increasingly ambitious steps
towards abstraction.

\begin{itemize}
    \item If the lion and the mathematician are confined
    to a straight line, which we identify with $\mathbb{R}$,
    their distance is simply
    \[
        d(x,y)=|x-y|.
    \]

    \item If we allow them to move around in the plane,
    the Pythagorean theorem comes to our aid (Figure~\ref{fig:2d-distance}), giving
    \[
        d(x,y)=\sqrt{(x_1-y_1)^2+(x_2-y_2)^2}.
    \]

    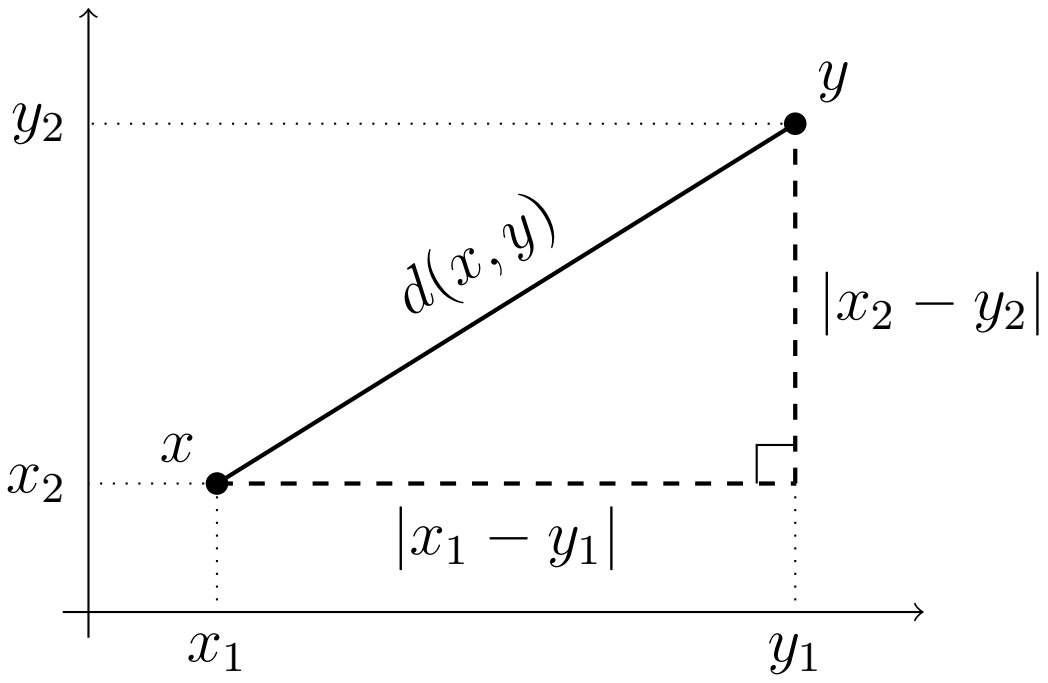
\begin{figure}[htbp]
    \centering
    \begin{tikzpicture}[scale=0.85]
        \draw[->] (-0.2,0) -- (6.5,0);
        \draw[->] (0,-0.2) -- (0,4.7);

        \coordinate (X) at (1,1);
        \coordinate (Y) at (5.5,3.8);
        \coordinate (Z) at (5.5,1);

        \draw[thick] (X) -- (Y)
            node[midway,above,sloped] {$d(x,y)$};

        \draw[dashed,thick] (X) -- (Z)
            node[midway,below] {$|x_1-y_1|$};

        \draw[dashed,thick] (Z) -- (Y)
            node[midway,right] {$|x_2-y_2|$};

        \draw (5.2,1) -- (5.2,1.3) -- (5.5,1.3);

        \fill (X) circle (2.5pt)
            node[above left] {$x$};
        \fill (Y) circle (2.5pt)
            node[above right] {$y$};

        \draw[dotted] (1,1) -- (1,0)
            node[below] {$x_1$};
        \draw[dotted] (5.5,1) -- (5.5,0)
            node[below] {$y_1$};
        \draw[dotted] (1,1) -- (0,1)
            node[left] {$x_2$};
        \draw[dotted] (5.5,3.8) -- (0,3.8)
            node[left] {$y_2$};
    \end{tikzpicture}
    \caption{Euclidean distance in the plane}
\label{fig:2d-distance}
    \end{figure}

    \item There is, of course, little to prevent us
    from generalising this formula to $\mathbb{R}^n$,
    even if we have considerable difficulty imagining
    what a $17$-dimensional lion might look like.
    We obtain the familiar Euclidean metric
    \[
        d(x,y)=\sqrt{\sum_{j=1}^{n}(x_j-y_j)^2}.
    \]

    \item Must the objects whose distance we wish to
    measure even be points in Euclidean space?
    Given two continuous functions $f,g\colon[0,1]
    \to\mathbb{R}$, we may define their distance
    through the supremum norm:
    \[
        d(f,g)=\|f-g\|_{\infty}
        =\sup_{x\in[0,1]}|f(x)-g(x)|.
    \]

    \item How about measuring the distance between
    two sets? Given two non-empty compact subsets
    $A$ and $B$ of a metric space $(X,d)$, we may
    introduce the \textit{Hausdorff metric}
    \[
        d_H(A,B)=\max\left\{
        \sup_{a\in A}d(a,B),
        \sup_{b\in B}d(b,A)
        \right\},
    \]
    where $d(x,A)=\inf_{a\in A}d(x,a)$.

    \item We may even speak of the distance between
    two probability measures $\mu$ and $\nu$ on a
    measurable space $(\Omega,\mathcal{F})$, as
    exemplified by the \textit{total variation distance}
    \[
        d_{\mathrm{TV}}(\mu,\nu)
        =\sup_{A\in\mathcal{F}}|\mu(A)-\nu(A)|.
    \]
\end{itemize}

\noindent
Notice what has happened here. We have gradually
abandoned the original physical interpretation of
distance while retaining much of its mathematical
structure. We can now speak quite comfortably of two
probability distributions being arbitrarily close to
one another, despite neither occupying a physical
location. Things become even more interesting in
topology, where we can dispense with the notion of
distance altogether and still meaningfully discuss
convergence, continuity, and neighbourhoods.\\

\noindent
I'm reasonably confident that none of my ancestors
ever needed to estimate the total variation distance
between two probability measures while escaping from
a lion. Nevertheless, the very intuition through which
I understand such a distance may owe something to
their ability to escape from one.\\

\noindent
There remains, however, one aspect of Borcherds's observation which I find considerably more difficult to explain. Even if we were to understand how a human being is capable of studying large cardinals, \textit{why on earth would anyone want to do so?}

 \section{Why do some humans actually enjoy doing maths?}

\noindent
Amusingly, it turns out that our evolutionary cousins,
monkeys, are also willing to make certain sacrifices to
satisfy their curiosity! To catch a glimpse of the
possible evolutionary origins of curiosity, let us
consider an experiment conducted by Blanchard, Hayden,
and Bromberg-Martin in 2015~\cite{Blanchard2015}.\\

\noindent
The researchers presented monkeys with a series of
gambles involving water rewards. The monkeys were given
a choice between options that provided advance information
about the outcome of a gamble and options that withheld
this information until later. Crucially, obtaining this
information in advance did not enable them to alter the
outcome in any way. Nevertheless, the monkeys were willing
to sacrifice a portion of their water reward simply to
find out the outcome a little earlier.\\

\noindent
Now, why does this matter? Information, it seems, can
possess an intrinsic value to an organism even when it
offers no immediate practical advantage. From an
evolutionary perspective, a general tendency towards
curiosity could be advantageous. Exploring unfamiliar
environments, discovering new food sources, and
understanding causal relationships could all improve
one's chances of survival. Once such a mechanism exists,
however, it might also motivate individuals to investigate
questions of no apparent survival value. Much as monkeys
are willing to sacrifice water to satisfy their curiosity,
mathematicians are occasionally willing to sacrifice
sleep, financial stability, and several years of their
lives in an attempt to settle a seemingly useless problem
such as the Collatz conjecture.\footnote{I too have tried to prove it. My attempt, at least, terminated.}\\

\noindent
Next, let me invite you to recall the last time you
attempted to solve a particularly difficult mathematical
problem. You might spend an hour staring at a piece of
paper, trying various approaches and getting absolutely
nowhere. Eventually, you decide to take a break and have
a shower. Then, just as you are shampooing your hair,
it happens. All the pieces of the jigsaw puzzle suddenly
fall into place. You have just experienced what is
commonly known as a \textit{Eureka!} moment. And what
an extraordinarily satisfying experience it is!\\

\noindent
Such experiences have, in fact, been the subject of
academic investigation. In 2005, Liljedahl~\cite{Liljedahl2005}
studied a group of undergraduate students preparing to
become elementary school teachers, some of whom initially
considered themselves incapable of doing mathematics.
He examined their accounts of sudden mathematical
discoveries and the effects these experiences had on
their attitudes towards the subject. Recurring themes
included feelings of pleasure, a sense of accomplishment,
increased confidence, and even a reversal of previously
negative attitudes towards mathematics. His findings
suggest that the experience of discovering a solution
oneself can substantially influence one's relationship
with the subject.\\

\noindent
For the benefit of our non-mathematical readers, let us
try to experience a little of this pleasure ourselves.
Consider the following elementary problem, famously
associated with the young Carl Friedrich Gauss.
Suppose your teacher asks you to evaluate
\[
    S=1+2+3+\cdots+99+100.
\]
Of course, you could simply proceed by computing
$1+2=3$, then $3+3=6$, then $6+4=10$, and so on.
After a few additions, however, you might start to
feel a little lazy (at least, I would). So you begin
to wonder whether there is a shorter way of going
about it.\\

\noindent
You notice that adding the first number to the last
gives $1+100=101$. Adding the second number to the
second-to-last gives $2+99=101$. And, lo and behold,
$3+98=101$ as well! Continuing in this fashion, we
can arrange the hundred numbers into fifty pairs,
each summing to $101$. Hence
\[
    S=\underbrace{(1+100)+(2+99)+\cdots+(50+51)}
    _{50\text{ pairs}}
    =50\times101=5050.
\]
\textit{Voilà!}\\

\noindent
Now let me leave you with another little puzzle.
Can you show that
\[
    1+3+5+\cdots+(2n-1)=n^2?
\]
I shall resist the temptation to give away the solution,
although I cannot resist offering a small
hint.\footnote{Try expressing $2k-1$ as the difference
of two consecutive perfect squares and see what happens
when you add everything together.}\\

\noindent
Of course, both of these are exceedingly well-known
results, and their proofs are only a few clicks away.
Yet I suspect that many readers would derive considerably
more satisfaction from discovering the second proof
themselves than from looking it up on the internet.\\

\noindent
Another answer that frequently comes up when one asks
mathematicians why they enjoy mathematics is the
\textit{beauty} of the subject. Beauty, however, is
a rather subjective notion, as anyone who has ever
disagreed with a friend's taste in romantic partners
would readily acknowledge. Nevertheless, in 2014,
Zeki, Romaya, Benincasa, and Atiyah~\cite{Zeki2014}
set out to investigate the neurological basis of
mathematical beauty. The researchers recruited 15
mathematicians and asked them to rate a collection
of mathematical formulae according to their perceived
beauty. The participants subsequently underwent
functional magnetic resonance imaging (fMRI) while
viewing these formulae.\\

\noindent
Interestingly, the perceived beauty of mathematical
formulae correlated with activity in the medial
orbitofrontal cortex, a region of the brain also
associated with aesthetic experiences arising from
other sources, including visual art and music.
For those curious about the aesthetic preferences
of the participating mathematicians, the formula
most consistently rated as beautiful was, perhaps
unsurprisingly, Euler's identity
\[
    e^{i\pi}+1=0.
\]
The rather unfortunate distinction of being the
formula most consistently rated as ugly went to
Ramanujan's celebrated series for $1/\pi$,
\[
    \frac{1}{\pi}
    =\frac{2\sqrt{2}}{9801}
    \sum_{k=0}^{\infty}
    \frac{(4k)!(1103+26390k)}
    {(k!)^4\,396^{4k}}.
\]
I must confess that I disagree with the participants
on the latter.\footnote{To me, the appearance of
seemingly arbitrary integers such as $1103$ and
$26390$ in such a rapidly converging series is
precisely what makes it so fascinating.}
But then again, beauty is in the eye of the beholder.\\

\noindent
The studies discussed so far, however, leave one
important word in the title of this section
unaccounted for: \textit{some}. If mathematical
discovery and mathematical beauty can be sources
of such pleasure, why do so many people actively
dislike mathematics?\\

\noindent
In a longitudinal study published in 2017,
Pekrun et al.~\cite{Pekrun2017} followed 3,425
German students from Grades 5 to 9, collecting
data annually over five years. They investigated
the relationship between mathematical achievement
and emotions such as enjoyment, pride, anxiety,
boredom, and hopelessness. Their findings revealed
a reciprocal relationship.
\begin{itemize}
    \item Enjoyment and pride predicted better
    subsequent mathematical performance.
    \item Better mathematical performance predicted
    greater subsequent enjoyment and pride.
    \item Negative emotions predicted poorer
    subsequent mathematical performance.
    \item Poorer mathematical performance predicted
    stronger subsequent negative emotions.
\end{itemize}
These relationships persisted even after controlling
for intelligence, gender, and family socioeconomic
status.\\

\noindent
All this leaves me wondering about a rather personal
question. \textit{Do I enjoy mathematics because I
am reasonably good at it, or am I reasonably good
at mathematics because I enjoy it?} Perhaps both.

\section{So what's next?}

\noindent
Having spent the past few pages discussing lions,
monkeys, and the evolutionary origins of mathematical
reasoning, let us return to the rather uncomfortable
subject with which I began this article.\\

\noindent
One thing that I have found particularly interesting
about the recent developments in artificial intelligence
is how differently members of the mathematical community
have reacted to them. While some are genuinely excited
by the prospect of seeing long-standing conjectures
resolved within their lifetimes, others are considerably
more disturbed by it. I suspect that the experiments
discussed in the preceding section might offer us
some insight into these seemingly contradictory
reactions.\\

\noindent
On the one hand, much like our curious monkeys, we
derive a certain satisfaction from simply knowing
the answer to a question that has been bothering us.
On the other hand, there is also considerable pleasure
in the process of discovering the answer ourselves.
Had someone told me three years ago that I would
soon get to read a proposed proof of the Riemann hypothesis,
I would have been absolutely delighted. Had someone
offered to tell me the solution to a problem on which
I had spent the preceding three years of my life,
I suspect that my reaction would have been somewhat
more complicated. Curiously enough, both sentiments
can coexist within the same mathematician.\\

\noindent
There is, in fact, something rather amusing about our
profession. We devote much of our lives to reducing
the number of unsolved problems in mathematics, yet
the prospect of having someone (or something) do so
too efficiently seems to terrify many of us.\\

\noindent
Whatever our personal feelings towards artificial
intelligence may be, it is already here. It would be
rather unreasonable to ask the rest of the world to
unplug these machines simply because a group of
mathematicians would like to retain the pleasure of
solving their own problems, particularly in view of
the potential benefits that these technologies may
bring to other areas of human endeavour. The question
of how we are to coexist with them, however, remains
very much open.\\

\noindent
I have occasionally heard the reassuring argument
that computers have long surpassed humans at chess,
yet millions of people around the world continue
to enjoy playing it. While I find considerable merit
in this argument, I would like to point out that
being able to enjoy an activity and being able to
earn a living from it are two rather different
things. As someone who is about to graduate with
a degree in mathematics and is currently applying
for PhD programmes, I must confess that the assurance
that I shall always be able to enjoy mathematics
in my spare time is only moderately comforting.\\

\noindent
I suspect that the mathematical community will
eventually have to reconsider what it means to make
a significant mathematical contribution. Traditionally,
we have celebrated mathematicians for the difficult
problems they have solved, the ingenious techniques
they have introduced, and the beautiful theories
they have developed. Perhaps greater emphasis will
be placed on asking interesting questions, recognising
unexpected connections between seemingly unrelated
fields, and communicating mathematical ideas to
others. Having already been spectacularly wrong
about the creative limitations of artificial
intelligence, however, I am somewhat reluctant to
make another prediction about what it will never
be able to do.\\

\noindent
Personally, I am inclined to believe that a beautiful
theorem remains beautiful regardless of whether its
proof was discovered by a human or a machine.
What I find considerably more difficult to reconcile
myself with is the possibility that I might be
deprived of the opportunity to discover it myself.\\

\noindent
And yet, throughout my undergraduate education, I
have spent countless hours struggling with mathematical
problems whose solutions were already known, many
of them long before my great-grandparents were born.
I was perfectly aware of this fact at the time.
Strangely enough, it did very little to diminish
the satisfaction I experienced upon solving them.
I wonder, then, why the knowledge that a machine
might already have solved a problem should make
so much of a difference.\\

\noindent
Perhaps we are not quite as different
from our fellow animals as we would like to believe after all.
We share with them a rudimentary sense of quantity,
a curiosity about the world around us, and, in the
case of some rather unfortunate mathematicians,
a place in the food chain.\\

\noindent
I do not know whether there will still be a place
for me in mathematical academia twenty years from
now. I do know, however, that there are several
mathematical problems I would very much like to
solve tomorrow morning.\\

\noindent
Perhaps humans were never meant to do mathematics.
I am rather glad that we decided to do it anyway.

\section*{Declaration}

\subsection*{Acknowledgement} I am supported by the Philip K H Wong Foundations Scholarship.

\subsection*{AI usage} I asked ChatGPT Astra 6.3 (medium) to perform literature searches, discuss ideas, write a Tikz code for Figures \ref{fig:matching}, \ref{fig:triangle}, \ref{fig:2d-distance}, and polish my writings.

\subsection*{Conflict of interest} The author declares no conflict of interest.

\subsection*{Data availability}
No datasets were generated or analyzed during the current study.

\end{document}